\documentclass[11pt,reqno]{amsart}
\usepackage[T1]{fontenc}
\usepackage{lmodern}
\usepackage{amsmath,amssymb,mathtools}
\usepackage{microtype}
\usepackage{enumitem}
\usepackage{booktabs,longtable,array}
\usepackage{xurl}
\usepackage[hidelinks]{hyperref}
\usepackage[nameinlink,noabbrev]{cleveref}
\usepackage[margin=1.12in]{geometry}
\hypersetup{pdftitle={Sacks's embedding conjecture is independent of ZFC.},
 pdfauthor={Keshav Srinivasan},
 pdfsubject={Turing degrees, Sacks forcing, and formal verification}}
\newtheorem{theorem}{Theorem}[section]
\newtheorem{proposition}[theorem]{Proposition}
\newtheorem{lemma}[theorem]{Lemma}
\newtheorem{corollary}[theorem]{Corollary}

\theoremstyle{definition}
\newtheorem{definition}[theorem]{Definition}
\newtheorem{remark}[theorem]{Remark}

\numberwithin{equation}{section}
\newcommand{\Cantor}{2^\omega}
\newcommand{\DT}{\mathcal D_T}
\newcommand{\leT}{\leq_T}

\newcommand{\PP}{\mathbb P}
\newcommand{\SSacks}{\mathbb S}

\newcommand{\cc}{\mathfrak c}
\newcommand{\dd}{\mathfrak d}
\newcommand{\SE}{\mathsf{SE}}
\newcommand{\ZFC}{\mathsf{ZFC}}
\newcommand{\CH}{\mathsf{CH}}
\newcommand{\Con}{\operatorname{Con}}
\newcommand{\supp}{\operatorname{supp}}

\newcommand{\Code}[1]{\nolinkurl{#1}}
\setlist[enumerate]{label=\textup{(\roman*)},leftmargin=*,itemsep=3pt}
\setlist[itemize]{leftmargin=*,itemsep=3pt}
\title[Sacks's embedding conjecture is independent of ZFC]
 {Sacks's embedding conjecture is independent of ZFC.}
\author{Keshav Srinivasan}
\address{Department of Mathematical Sciences, Yeshiva University,
 215 Lexington, New York, NY 10016, USA}
\email{ksrinivasan@gwu.edu}
\date{December 14, 2026}

\begin{document}
\begin{abstract}
Sacks's embedding conjecture, one of the oldest problems in computability
theory, states that every locally countable partial order of size at most
continuum is embeddable into the partial order of Turing degrees. We use Sacks
forcing to prove that Sacks's embedding conjecture, even for height three, is
independent of ZFC, assuming that ZFC is consistent. We give an end-to-end
formalization of this independence proof in Lean with no extra axioms. In the
final part of the paper, we prove in ZFC that every locally countable partial
order of cardinality at most the dominating number is embeddable into the
partial order of the Turing degrees, with one-to-one reductions witnessing the
positive comparisons.
\end{abstract}
\maketitle
\tableofcontents
\clearpage

\section{Introduction}\label{sec:intro}

Sacks's embedding conjecture, posed in 1963, is one of the oldest problems
in computability theory. It was conjecture \textup{(C4)} among the six
conjectures listed in the first edition of \emph{Degrees of Unsolvability}
\cite{Sacks1963}. The other five conjectures were subsequently resolved,
leaving the embedding conjecture as the last outstanding member of that
original list; Shore surveys their history and solutions \cite{Shore1997}.
The main theorem of this paper settles this remaining conjecture by proving
its independence of ZFC, assuming that ZFC is consistent. The negative result
already holds for partial orders of height three.

A partial order $(P,\leq_P)$ is \emph{locally countable} if
$\{q\in P:q\leq_P p\}$ is countable for every $p\in P$. The partial order
$(\DT,\leT)$ of Turing degrees is locally countable and has cardinality
$\cc=2^{\aleph_0}$. Sacks asked whether these two necessary conditions suffice
for embeddability \cite{Sacks1963}. Write $\SE$ for the assertion
\begin{equation}\label{eq:SE}
 \begin{gathered}
 \text{every locally countable partial order of size at most $\cc$}\\
 \text{admits an order embedding into $(\DT,\leT)$.}
 \end{gathered}
\end{equation}
An order embedding preserves and reflects the order. We impose no preservation
requirement on joins. The formulation with size exactly $\cc$ is equivalent:
one may pad a smaller order by isolated points.

Sacks proved the embedding theorem for orders of size at most $\aleph_1$
\cite{Sacks1961,Sacks1963}. Consequently $\CH$ implies $\SE$. Height two also
admits a positive theorem in ZFC, by work of Kumar--Raghavan and
Higuchi--Lutz \cite{KumarRaghavan2021,HiguchiLutz2023}. Higuchi and Lutz
identified a perfect-set obstruction at height three. Miller and Greenberg
proved that height-three orders still embed when at most $\aleph_1$ elements
occur as the least member of a three-element chain \cite{MillerGreenberg2024}.
The counterexample below has continuum many such elements.

\begin{theorem}\label{thm:main}
The assertion $\SE$ is independent of $\ZFC$, assuming $\Con(\ZFC)$.
More precisely:
\begin{enumerate}
\item $\ZFC+\CH$ proves $\SE$.
\item Let $V\models\ZFC$, put $\mu=(2^{\aleph_0})^V$ and
$\kappa=(\mu^+)^V$, and let $G$ be generic for the countable-support product
of $\kappa$ copies of ground-model Sacks forcing. In $V[G]$, the cardinal
$\kappa$ is preserved, $\cc=\kappa$, and a locally countable order of height
three and cardinality $\cc$ fails to embed into $\DT$.
\end{enumerate}
If $V\models\CH$, then $\kappa=\omega_2$ in the extension.
\end{theorem}

The proof is organized around a finite coding statement. Throughout, a
countable set may be finite. An ordinary finite join is denoted by $\oplus$;
countable joins are taken relative to a specified enumeration.

\begin{theorem}[Thirteen upper bounds]\label{thm:thirteen}
In the extension of \cref{thm:main}\textup{(ii)}, suppose that
$(x_\xi)_{\xi<\kappa}$ are distinct reals and that
$(b_A)_{A\in[\kappa]^{\leq\aleph_0}}$ are reals satisfying
\begin{equation}\label{eq:trace}
 x_\xi\leT b_A\quad\Longleftrightarrow\quad\xi\in A.
\end{equation}
For every real $z$ there is a family $F\subseteq[\kappa]^{\leq\aleph_0}$
of size at most thirteen such that
\[
 z\leT\bigoplus_{A\in F}b_A.
\]
Equivalently, every common Turing upper bound of these finitely many $b_A$
computes $z$.
\end{theorem}

There are two parts to the proof. Exactness in \eqref{eq:trace} first gives,
for each $z$, one upper bound $b_A$ and a ground-model real $d$ with
$z\leT b_A\oplus d$. A separate argument codes an arbitrary fixed ground-model
real into twelve upper bounds. The latter uses only the forward implication
in \eqref{eq:trace}, on ground-model countably infinite sets.

The finite-disagreement method is related to the perfect-set coding theorem
of Lutz and Siskind \cite[Theorem~4.3]{LutzSiskind2025}. Here the input family
need not contain a perfect subset. Two thinning arguments instead produce
matching continuous readings on disjoint groups of coordinates over a common
root. Temporary identification of matching inputs delays a detectable
disagreement, while independence of the coordinates supplies a later
disagreement. Cycling through three groups synchronizes the encoder with a
decoder that has no access to the construction.

Coordinate recovery is related to Notaro's analysis of constructibility
degrees in the side-by-side Sacks model \cite[Propositions~9 and~11]{Notaro2026}.
We give the required Turing reduction, with its ground-model parameter,
explicitly. The product facts used below are standard; see
Geschke--Quickert \cite[Section~6]{GeschkeQuickert2004}.

We give an end-to-end Lean~4 formalization of the independence proof,
available in the accompanying public repository \cite{SrinivasanLean2026}.
It follows the same decomposition into exact traces, coordinate recovery,
matching, delayed disagreements, and a final thirteen-bound contradiction.
Its endpoint is a sentence in the pure membership language together with
interpretation and syntactic independence theorems. Here \emph{no extra axioms}
means that the formalization introduces no additional mathematical axioms
beyond Lean's standard foundations: its only named axiom dependencies are
\Code{propext}, \Code{Classical.choice}, and \Code{Quot.sound}.
\Cref{sec:formalization} describes the correspondence, the role of Lean's
type theory and universes, and the distinction between the relative-consistency
assertion in \cref{thm:main} and the external consistency statements proved
in Lean's metatheory.

In the final part of the paper, \cref{app:dominating}, we prove in ZFC that
every locally countable partial order of cardinality at most the dominating
number $\dd$ embeds into the partial order of the Turing degrees, with
one-to-one reductions witnessing the positive comparisons. Thus
$\dd=\cc$ suffices for Sacks's embedding conjecture. This positive theorem
is proved separately from the independence argument and is not part of
the accompanying Lean formalization.

\section{The order obstruction}\label{sec:obstruction}

For an infinite cardinal $\kappa$, form disjoint collections of points
\[
 \{p_\xi:\xi<\kappa\},\qquad
 \{q_A:A\in[\kappa]^{\leq\aleph_0}\},\qquad
 \{r_F:F\in[[\kappa]^{\leq\aleph_0}]^{\leq13}\},
\]
and one further point $*$. Declare
\[
 p_\xi<q_A\ \Longleftrightarrow\ \xi\in A,
 \qquad q_A<r_F\ \Longleftrightarrow\ A\in F,
\]
and take the reflexive and transitive closure, with no further comparisons.
In particular, $*$ is isolated. Call this order $P_\kappa$.

\begin{lemma}\label{lem:obstruction}
If $\kappa=\cc$, then $P_\kappa$ is locally countable, has cardinality
$\cc$, and has height exactly three. Under the conclusion of
\cref{thm:thirteen}, it does not embed into $\DT$.
\end{lemma}
\begin{proof}
A top point has at most thirteen middle predecessors, and its bottom
predecessors form a finite union of countable sets. The other lower sets
are also countable. A chain of size three exists, and no chain has size
four. Since
$|[\kappa]^{\leq\aleph_0}|\leq\cc^{\aleph_0}=\cc$, the entire order has
size $\cc$.

Suppose an embedding exists, and choose real representatives $x_\xi,b_A,z$
of the images of $p_\xi,q_A,*$, respectively. They satisfy
\eqref{eq:trace}. Choose $F$ as in \cref{thm:thirteen}. The image of
$r_F$ is an upper bound of the finitely many degrees represented by $b_A$
for $A\in F$, so it computes their join and hence $z$. Order reflection
would imply $*\leq r_F$, a contradiction.
\end{proof}

\begin{remark}[The list presentation]\label{rem:lists}
The formalization uses a closely related presentation on binary reals.
Two initial bits indicate a bottom point, a middle point, a top point, or an
isolated point. A middle point codes a sequence of bottom labels; a top
point codes a tuple of thirteen middle points. Repetition is allowed.
Membership in the listed range determines the comparisons, and all other
comparisons follow by reflexivity and transitivity. This presentation has
countable lower sets and height three. Its proof uses the same exact-trace
and finite-upper-bound obstruction. The countable-subset formulation of
the finite-cover theorem is also verified directly in
\Code{Sacks.Matching.thirteen_sets}; the list and set presentations need
not be identified as partial orders.
\end{remark}

\section{Coherent countable extensions and the positive direction}
\label{sec:positive}

We give a countable extension argument that also supplies the coherent
embeddings used in the positive Boolean-valued model.  Its invariant is
formulated in terms of finite tuples and therefore passes to increasing
unions.  This is the invariant implemented in
\Code{Diagram.lean}, \Code{Extension.lean}, and
\Code{Schedule.lean}.

\subsection{Finite column diagrams}
\label{pos:diagrams}

Fix a primitive recursive pairing function
\(\langle\cdot,\cdot\rangle:\omega^2\to\omega\) satisfying
\(\langle i,k\rangle\geq\max\{i,k\}\), and put
\[
 c_i(k)=\langle i+1,k\rangle+1,
 \qquad f(k)=\langle 0,k\rangle+1.
\]
The ranges of the maps \(c_i\) and \(f\) are pairwise disjoint, and
\(c_i(k)>k\) and \(f(k)>k\).  The positions \(f(k)\) will be left free.
For a set \(B\), an \emph{assignment} is a family
\(Y=(Y_b)_{b\in B}\) of elements of \(2^\omega\).

A \emph{finite column diagram} \(D\) is a finite set of triples
\((b,i,a)\), representing the equations
\begin{equation}
 Y_b(c_i(k))=Y_a(k)\qquad(k\in\omega).
 \label{pos:eq:column}
\end{equation}
We require that for each pair \((b,i)\) at most one triple
\((b,i,a)\) belongs to \(D\).  A finite diagram may also prescribe
finitely many bits.  Tracing a bit through its column equations
strictly decreases its numerical index.  Thus every trace terminates
at a bit to which no equation applies.

In particular, from any assignment \(F\) we obtain an assignment
\(\operatorname{Sol}_D(F)\) satisfying all the column equations:
follow the unique trace of each bit and give it the value assigned by
\(F\) at the terminal position.  The following properties will be used
repeatedly.

\begin{enumerate}
 \item If \(D\) has no equation with left-hand variable \(a\), then
 \(\operatorname{Sol}_D(F)_a=F_a\).
 \item If \(Y\) satisfies \(D\) and
 \(F_b\mathbin{\upharpoonright}m
 =Y_b\mathbin{\upharpoonright}m\) for every \(b\), then
 \(\operatorname{Sol}_D(F)_b\mathbin{\upharpoonright}m
 =Y_b\mathbin{\upharpoonright}m\) for every \(b\).
 \item Suppose \(B\) is partially ordered, every triple \((b,i,a)\)
 in \(D\) satisfies \(a\leq b\), and \(Y\) satisfies \(D\).
 If \(F_b=Y_b\) whenever \(x\nleq b\), then
 \(\operatorname{Sol}_D(F)_b=Y_b\) whenever \(x\nleq b\).
 \item For every \(b,k\),
 \(\operatorname{Sol}_D(F)_b(f(k))=F_b(f(k))\).
\end{enumerate}

For the third assertion, a trace starting at a variable outside the
upper cone of \(x\) stays outside that cone.  All four assertions also
follow directly by induction on the bit index.  Neither the tracing
procedure nor these assertions require the partial order to be
well-founded.

\subsection{Open tests and the extension invariant}
\label{pos:tests}

For each oracle program \(e\), let
\[
 U_e=\{(u,v)\in(2^\omega)^2:
          (\exists n)\ \Phi_e^v(n)\mathord\downarrow\neq u(n)\}.
\]
These are open sets.  We shall use a countable family \(\mathcal U\)
of open sets of finite arity containing every \(U_e\) and closed under
the following operation.  Take finitely many formal old and new
variables, a functional column diagram whose left-hand variables
are all new, a finite bit prescription, and an instance of a member
of \(\mathcal U\) on a tuple of the variables.  Project the set of
solutions of these constraints onto the old variables.
Tuples may have repeated entries, and the operation may introduce
additional variables.

\begin{lemma}[Finite-diagram projection]
\label{pos:lemma:projection}
The projection just described is open.  Consequently a countable
family \(\mathcal U\) with the required closure properties exists.
\end{lemma}

\begin{proof}
Let \(R\) be an assignment to the old variables in the projection,
and choose a witnessing full assignment \(Y\).  Some common finite
prefix length \(m\) on all the variables preserves the bit
prescription and the required open-set membership.  If \(R'\) agrees
with \(R\) through this length, let \(F\) agree with \(R'\) on the old
variables and with \(Y\) on the new variables.  The assignment
\(\operatorname{Sol}_D(F)\) extends \(R'\), satisfies the equations,
and agrees with \(Y\) through length \(m\).  It is therefore a
witness for \(R'\).

There are countably many finite templates for this operation when
formal variables are numbered by natural numbers.  Starting with the
sets \(U_e\), close under these templates in finitely many successive
steps and take the union.  The resulting family is countable.
\end{proof}

\begin{definition}
\label{pos:def:good}
An assignment \(Y\) on a partially ordered set \(A\) is
\emph{flexible} if the following holds.  Whenever
\(U\in\mathcal U\), \(\bar a\) is a finite tuple from \(A\), and
\(Y_{\bar a}\notin U\), then for every \(x\in A\) and \(n\in\omega\)
there is an assignment \(Z\) on \(A\) such that
\begin{align*}
 &Z_{\bar a}\notin U,\qquad Z_x\neq Y_x,\\
 &Z_y\mathbin{\upharpoonright}n
       =Y_y\mathbin{\upharpoonright}n
       \quad(y\in A),\\
 &Z_y=Y_y\quad(y\in A,\ x\nleq y).
\end{align*}
It is \emph{good} if it is flexible and
\(Y_x\leq_TY_y\) whenever \(x\leq y\).
The assignment witnessing flexibility is not required to be good.
\end{definition}

\begin{lemma}
\label{pos:lemma:compare}
If \(Y\) is good on \(A\), then
\[
 x\leq y\quad\Longleftrightarrow\quad Y_x\leq_TY_y
 \qquad(x,y\in A).
\]
\end{lemma}

\begin{proof}
Only the reverse implication needs proof.  Suppose that
\(\Phi_e^{Y_y}=Y_x\) and \(x\nleq y\).  Then
\((Y_x,Y_y)\notin U_e\).  Flexibility, applied with designated point
\(x\), gives \(Z_x\neq Y_x\), \(Z_y=Y_y\), and
\((Z_x,Z_y)\notin U_e\).  The total computation
\(\Phi_e^{Z_y}=\Phi_e^{Y_y}=Y_x\) disagrees with \(Z_x\) somewhere,
which is a contradiction.
\end{proof}

\begin{lemma}[Countable extension]
\label{pos:lemma:extension}
Let \(B\) be a countable partially ordered set, let \(A\subseteq B\)
be a down-set, and let \(X\) be good on \(A\).  There is a good
assignment \(Y\) on \(B\) extending \(X\).
\end{lemma}

\begin{proof}
A condition consists of a finite functional column diagram \(D\),
finitely many prefix prescriptions, and a witnessing assignment on
\(B\).  Every triple \((b,i,a)\in D\) must satisfy
\[
 b\in B\setminus A,\qquad a\in B,\qquad a\leq b.
\]
All solutions must extend \(X\).  We may write the prescriptions as
specified prefixes of one common length \(\ell\) at finitely many
variables.  The witness makes the set \(C_p\) of solutions of a
condition \(p\) nonempty.  It is a compact subset of
\((2^\omega)^B\).  A stronger condition adds equations and restricts
the solution set.

There are three elementary extension operations.  First, any finite
prefixes of a solution can be prescribed.  Second, a required
comparison \(a\leq b\), with \(b\notin A\), can be recorded by a new
column equation.  Choose \(i\geq\ell\) larger than every column index
already used, and insert \((b,i,a)\).  Apply the solution operator for
the enlarged diagram to the current witness.  No old variable has a
left-hand equation, so its value stays fixed.  Every newly affected
bit has index at least \(\ell\); tracing decreases indices, so all
existing prescriptions are preserved.  This gives a stronger
condition.

Third, fix \(U\in\mathcal U\) and a tuple \(\bar b\) from \(B\).
If some solution of the current condition has its \(\bar b\)-tuple
in \(U\), prescribe enough of that solution to ensure membership
for every subsequent solution.  Otherwise every solution already
avoids \(U\).  Thus the test can always be decided.

Schedule all comparisons with larger point in \(B\setminus A\),
all individual bits of the new reals, and all instances of tests
from \(\mathcal U\).  There are countably many requests.  The
resulting decreasing sequence of nonempty compact solution sets
has a common member \(Y\).  It extends \(X\).  Comparisons with
larger point in \(A\) were already satisfied because \(A\) is a
down-set; every other comparison has been inserted as a column.
Hence \(Y\) satisfies the positive reductions.

It remains to prove flexibility.  Suppose \(Y_{\bar b}\notin U\).
The decision made for this instance supplies a finite condition
\(p\) such that
\begin{equation}
 W_{\bar b}\notin U\quad\text{for every }W\in C_p.
 \label{pos:eq:decided-negative}
\end{equation}
Let \(D\) be its diagram and \(\ell\) its prefix length.
List the old variables occurring in \(D\), its prescriptions, or
\(\bar b\) as a finite tuple \(\bar a\).  By
Lemma~\ref{pos:lemma:projection}, there is \(V\in\mathcal U\)
such that, for every assignment \(R\) to these old variables,
\[
 R\in V
 \quad\Longleftrightarrow\quad
 \text{some extension of \(R\) satisfies \(D\), the prescriptions,
 and has its \(\bar b\)-tuple in \(U\)}.
\]
Values at old variables outside \(\bar a\) do not occur in these
finite constraints.  Equation~\eqref{pos:eq:decided-negative}
therefore implies \(X_{\bar a}\notin V\).

Fix a designated \(x\in B\) and \(n\in\omega\), and put
\(m=\max\{n,\ell\}\).  If \(x\in A\), apply the flexibility of \(X\)
to \(V,\bar a,x,m\), obtaining an old assignment \(R\) which
avoids \(V\), changes \(X_x\), agrees with \(X\) through length
\(m\) everywhere, and fixes each old point outside the upper cone
of \(x\).  If \(x\notin A\), use \(R=X\).

Define a preliminary assignment \(F\) on \(B\) by using \(R\) on
\(A\) and \(Y\) on \(B\setminus A\).  In the case \(x\notin A\),
flip the single bit \(F_x(f(m))\).  Set
\(Z=\operatorname{Sol}_D(F)\).  The properties of the solution
operator give
\[
 Z_y\mathbin{\upharpoonright}m
       =Y_y\mathbin{\upharpoonright}m\quad(y\in B),
 \qquad
 Z_y=Y_y\quad(x\nleq y).
\]
Also \(Z_x\neq Y_x\): for an old \(x\) this follows from
\(Z_x=R_x\), and for a new \(x\) it follows from the free bit
at \(f(m)\).  Finally, \(Z\) satisfies \(D\) and the prescribed
prefixes.  If \(Z_{\bar b}\in U\), it would witness
\(R_{\bar a}\in V\), contrary to the choice of \(R\).
This proves flexibility and completes the extension.
\end{proof}

\subsection{Unions and coherent recursion}
\label{pos:coherence}

\begin{lemma}[Finite character]
\label{pos:lemma:finite-character}
The union of an increasing coherent chain of good assignments is good.
The same conclusion holds when the orders vary with the stages,
provided their restrictions to earlier domains agree.
\end{lemma}

\begin{proof}
A positive comparison involves two points and is witnessed at one
stage.  For flexibility, a failed test, its finite tuple, and the
designated point all occur at one stage.  Take the perturbation
provided there, and leave all other values of the union unchanged.
The test still fails, the designated value changes, and the
required prefixes and values outside its upper cone are preserved.
\end{proof}

\begin{theorem}[Sacks]
\label{pos:theorem:aleph-one}
Every locally countable partial order of cardinality at most
\(\aleph_1\) embeds into the Turing degrees.  In particular, the
continuum hypothesis implies Sacks's embedding statement.
\end{theorem}

\begin{proof}
Well-order the points as \((p_\alpha)_{\alpha<\lambda}\), where
\(\lambda\leq\omega_1\), and let
\[
 P_\alpha=\bigcup_{\beta\leq\alpha}
               \{x\in P:x\leq p_\beta\}.
\]
Each \(P_\alpha\) is a countable down-set.  By recursion on
\(\alpha\), apply Lemma~\ref{pos:lemma:extension} to extend the
union of the previously constructed assignments to \(P_\alpha\).
That union is good by Lemma~\ref{pos:lemma:finite-character}.
The final union is good on all of \(P\).  By
Lemma~\ref{pos:lemma:compare}, sending \(x\) to the Turing degree
of \(Y_x\) preserves and reflects the order.  Antisymmetry makes
this map injective.
\end{proof}

We will also use the tree version of this recursion.  Suppose a
well-founded tree has, at each node \(p\), a countable partially
ordered domain \(D_p\).  Along extensions the domains increase,
their orders agree on overlaps, and earlier domains are down-sets
of later ones.  At a node \(p\), take the coherent union over its
proper predecessors and apply the countable extension lemma to
\(D_p\).  The predecessors of \(p\) form a chain, so finite
character proves that this union is good.  Well-founded recursion
therefore gives good assignments \(Y^p\) satisfying
\[
 Y^q\mathbin{\upharpoonright}D_p=Y^p
 \quad\text{whenever \(q\) extends \(p\)}.
\]
This is the coherent recursion formalized in
\Code{Schedule.lean}; \Code{AlephOne.lean} specializes it to
the chain used in Theorem~\ref{pos:theorem:aleph-one}.

\subsection{The countably closed positive model}
\label{pos:collapse}

For the positive Boolean-valued model, work over a ground model
\(V\) of ZFC and let \(\mathbb C\) consist of countable sequences
of ground-model reals, ordered by end extension.  Equivalently,
the domains are countable initial segments of a fixed well-order
of \(2^\omega\).  The union of a decreasing countable sequence
of conditions is a condition.  Thus \(\mathbb C\) is countably
closed, and any real name can be decided by a single
strengthening: decide its bits successively and take a lower bound.
The same applies to a countable sequence of real names, since
such a sequence can be coded by one real.

The coherent extension argument gives the following direct form of
the positive forcing theorem.

\begin{proposition}
\label{pos:proposition:collapse}
The forcing \(\mathbb C\) forces that every locally countable
partial order of size at most the continuum embeds into the
Turing degrees.
\end{proposition}

\begin{proof}
By relabelling points with reals and adding unused reals as isolated
points, it suffices to consider a name \(\dot R\) for a locally
countable partial order on \(2^\omega\).  Fix a condition \(p\)
forcing this assertion, and work below \(p\).  All reals in the
extension are ground-model reals.

Say that \(q\) \emph{settles the predecessors of \(x\)} if it
decides \(\check y\,\dot R\,\check x\) for every ground real \(y\),
and the set
\[
 \{y:q\Vdash\check y\,\dot R\,\check x\}
\]
is countable in \(V\).  For any \(x\), conditions with this
property are dense.  Indeed, first choose a name for a countable
list covering the predecessors of \(x\).  By countable closure,
strengthen to decide the list as a sequence of ground reals.
Then decide the countably many comparisons with its entries.
Every other ground real is forced not to be a predecessor.
Once the predecessor set is settled, all its membership decisions
persist under strengthening.

For a condition \(q\), let
\[
 y\,R_q\,x\quad\Longleftrightarrow\quad
 q\Vdash\check y\,\dot R\,\check x.
\]
Call \(x\) \emph{ready at \(q\)} if it occurs among the labels
of \(q\), the predecessors of \(x\) are settled at \(q\), and
the predecessors of every \(y\,R_q\,x\) are also settled there.
Let
\[
 D_q=\bigcup\bigl\{\{y:y\,R_q\,x\}:x
                       \text{ is ready at }q\bigr\}.
\]
The labels of \(q\) are countable, so \(D_q\) is countable.
Every element of \(D_q\) has its predecessor set settled at \(q\).
Consequently \(R_q\) is a partial order on \(D_q\).

If \(r\leq q\), readiness persists, \(D_q\subseteq D_r\), and
the two orders agree on \(D_q\).  Moreover, \(D_q\) is a down-set
of \(D_r\): if \(y\in D_q\) and \(r\Vdash\check x\,\dot R\,\check y\),
the settled predecessor set of \(y\) implies that already
\(q\Vdash\check x\,\dot R\,\check y\), whence \(x\in D_q\).

For each ground real \(x\), the set of conditions \(q\) with
\(x\in D_q\) is dense.  To see this, settle the predecessors of
\(x\), then successively settle the predecessor sets of each
member of that countable set, take a lower bound, and append
\(x\) as a label.  Reflexivity ensures that \(x\) then belongs
to \(D_q\).

Apply the coherent tree recursion to
\((D_q,R_q)_{q\leq p}\), obtaining good assignments \(Y^q\).
Compatible conditions in \(\mathbb C\) are comparable.
For a generic filter \(H\) containing \(p\), define \(Y_x\)
using \(Y^q_x\) at any \(q\in H\) with \(x\in D_q\).
Density gives existence, and coherence gives independence of
the choice.  Given \(x,y\), a common strengthening in \(H\)
has both in its domain and settles their comparison.  At that
condition Lemma~\ref{pos:lemma:compare} gives
\[
 x\,R\,y\quad\Longleftrightarrow\quad Y_x\leq_TY_y.
\]
This is the required embedding.
\end{proof}

In the formal proof, \Code{Collapse.lean} constructs the settled
domains, and \Code{Positive.lean} glues the coherent ground
assignments into Boolean-valued real names.  Its theorem
\Code{Sacks.Collapse.yes} is the Boolean-valued version of
Proposition~\ref{pos:proposition:collapse}.  Thus the formal
positive model uses the same countable extension construction as
the ordinary theorem.

\section{The Sacks product}\label{sec:product}

Work over a ground model $V\models\ZFC$, and put
\[
 \mu=(2^{\aleph_0})^V,\qquad \kappa=(\mu^+)^V.
\]
Cardinal computations made before passing to a generic extension are in
$V$. A Sacks tree is a nonempty, downward closed tree
$T\subseteq 2^{<\omega}$ such that every node has two incompatible
extensions in $T$. Write $[T]$ for its space of branches. Ground-model
Sacks forcing $\SSacks=\SSacks^V$ consists of these trees, ordered by
inclusion, with largest condition $2^{<\omega}$. For a node $t\in T$,
let $T\restriction t$ consist of the nodes of $T$ comparable with $t$.

Let $\PP$ be the countable-support product of $\kappa$ copies of
$\SSacks$, formed in $V$. Thus a condition $p$ assigns a ground-model
Sacks tree $p(\alpha)$ to each $\alpha<\kappa$, with
\[
 \supp(p)=\{\alpha:p(\alpha)\ne 2^{<\omega}\}
\]
countable, and $q\leq p$ means coordinatewise inclusion. For a ground
set $I\subseteq\kappa$, write $\PP_I$ for the corresponding subproduct.
If $G$ is $\PP$-generic, let $g_\alpha$ be its generic branch at
coordinate $\alpha$. For countable $S\in V$ containing $\supp(p)$, put
\[
 K(p,S)=\prod_{\alpha\in S}[p(\alpha)].
\]
We use the product topology on this compact space. A listed support
$S$ may contain coordinates at which $p$ is the full tree. When an
actual support containing $S$ is required, one can restrict those
coordinates to proper perfect subtrees. This is a strengthening and
does not invalidate an existing continuous reading.

\subsection{Fusion and continuous reading}

For each Sacks tree $T$, enumerate its splitting nodes canonically as
$t_T(s)$, $s\in2^{<\omega}$: $t_T(\varnothing)$ is the stem, and
$t_T(s^\frown i)$ is the first splitting extension of
$t_T(s)^\frown i$. Write $U\leq_n T$ if $U\subseteq T$ and
$t_U(s)=t_T(s)$ whenever $|s|<n$. Thus $\leq_0$ is ordinary
strengthening. For finite $F\subseteq\kappa$, write
\[
 q\leq_{F,n}p\quad\Longleftrightarrow\quad
 q\leq p\ \text{ and }\ q(\alpha)\leq_n p(\alpha)
 \text{ for every }\alpha\in F.
\]
A front choice $\sigma\in(2^n)^F$ restricts $p(\alpha)$ to
$t_{p(\alpha)}(\sigma(\alpha))$ at each $\alpha\in F$; denote
the resulting condition by $p\restriction\sigma$.

\begin{lemma}[Fusion]\label{lem:fusion}
Suppose $F_n$ are increasing finite sets,
$p_{n+1}\leq_{F_n,n}p_n$, and
$\bigcup_nF_n$ contains $\bigcup_n\supp(p_n)$. Then
\[
 q(\alpha)=\bigcap_{n<\omega}p_n(\alpha)
\]
defines a condition $q\leq p_n$ for every $n$.
\end{lemma}
\begin{proof}
Each coordinate that occurs eventually belongs to every $F_n$.
Thereafter arbitrarily many splitting levels are protected, so their
stabilized splitting nodes witness that the intersection is perfect.
The support of the intersection is contained in the countable union
of the supports of the $p_n$.
\end{proof}

We record the finite-front decision procedure used with this lemma.
Given $p,F,n$ and a name $\dot\eta$ for an ordinal, there is
$q\leq_{F,n}p$ such that every $q\restriction\sigma$ decides
$\dot\eta$. Process the finitely many front choices in turn.
For the current choice, strengthen the corresponding restricted
condition to decide the name. At coordinates in $F$, retain the
other front pieces and replace only the selected piece by the
stronger subtree; at coordinates outside $F$, use the stronger
condition throughout. This preserves the protected splitting levels.
Later replacements only strengthen each previously processed front
piece, so its decision remains valid. The same procedure works for
membership in any prescribed dense open set.

\begin{lemma}[Continuous reading and countable covering]\label{lem:reading}
Below any condition, a countable family of names for reals and
natural numbers can be read continuously from the generic branches
on one countable ground-model support. The reading functions have
ground-model codes. More generally, for a name
$\dot f:\omega\to\operatorname{Ord}$, densely many conditions $q$
admit finite ground sets of ordinals $C_n$ such that
\[
 q\Vdash \dot f(n)\in C_n\qquad(n<\omega),
\]
and each value has a continuous reading into the discrete set $C_n$.
Consequently every countable set of ordinals in $V[G]$ is contained
in a countable set belonging to $V$.
\end{lemma}
\begin{proof}
At stage $n$, apply the finite-front procedure to decide the next
ordinal name on all current front choices. In the case of real names,
schedule their individual bits; for natural-number names, schedule
the names themselves. Choose increasing finite sets $F_n$ by
bookkeeping so that every coordinate introduced by any strengthening
eventually enters $F_n$. The fusion $q$ exists by \cref{lem:fusion}.

For each scheduled name, the finitely many decisions made at its
stage give a finite set $C_n$. A branch tuple determines a front
choice at that stage, and hence one of these decisions. This defines
a continuous reading: its value is constant on each of finitely
many clopen front pieces. Collecting the bit readings gives the
desired maps into $2^\omega$. All coordinates and all decision
tables used in the construction belong to $V$.

Apply this argument to a name enumerating a countable set of ordinals.
The countable ground set $\bigcup_nC_n$ covers its range. Since the
construction is available below every starting condition, the
conclusion holds in the generic extension.
\end{proof}

After a countable support is enumerated, the trees and the finite
clopen tables for real-valued or natural-number-valued readings can
be coded by a real in $V$. We interpret such codes on all branches
in later extensions. For ordinal-valued readings the finite output
labels are retained as ordinals; we do not assert that arbitrary
ordinal labels themselves have real codes. If a countable set
$E\subseteq\kappa$ belongs to $V[G]$, the proof also supplies a
countable $S\in V$ with
\[
 E\subseteq S\subseteq\kappa,
 \qquad E\in V[G\restriction S]:
\]
enlarge the reading support by the countable set of possible values
of an enumeration of $E$.

The same finite bounds show that $\PP$ is
$\omega^\omega$-bounding. For a name for a function in $\omega^\omega$,
the ground function $n\mapsto\max C_n$ bounds it below the fusion
condition. These fusion facts are standard; see
\cite[Section~6]{GeschkeQuickert2004}.

\subsection{Open assertions and coordinate deletion}

\begin{lemma}[Open truth]\label{lem:open}
Let $q\in\PP$, let $S\in V$ be countable with
$\supp(q)\subseteq S$, and let $K=K(q,S)$.
\begin{enumerate}
\item If $O\subseteq K$ is ground-coded and open, and
$q\Vdash (g_\alpha)_{\alpha\in S}\in O$, then $O$ is dense in $K$.
\item If $C\subseteq K$ is ground-coded and closed, and
$q\Vdash (g_\alpha)_{\alpha\in S}\in C$, then $C=K$.
\end{enumerate}
These statements apply to open or closed assertions expressed using
ground-coded continuous readings on $K$.
\end{lemma}
\begin{proof}
Every nonempty basic open subset of $K$ contains the full branch
product of a strengthening of $q$: restrict the finitely many
specified coordinates to the indicated finite nodes. If $O$ were
not dense, such a strengthening could be chosen in an open set
disjoint from $O$, contradicting the forced assertion. If $K\setminus
C$ were nonempty, the same construction inside that open set would
contradict the assertion that the input belongs to $C$.
\end{proof}

In particular, a convergent incorrect oracle computation has an open
finite witness. A forced equality with a continuous output real
therefore gives correctness at every point where the computation
converges. A forced convergence or finite disagreement gives a dense
open set of witnessing points. These are the two uses of
\cref{lem:open} in the matching construction.

For every ground set $I\subseteq\kappa$, restriction gives a product
isomorphism in $V$,
\[
 \PP\cong\PP_I\times\PP_{\kappa\setminus I}.
\]
For $\alpha<\kappa$, set
\[
 M_\alpha=V[G\restriction(\kappa\setminus\{\alpha\})].
\]
The remaining coordinate filter is $\SSacks^V$-generic over
$M_\alpha$, and adjoining that filter gives $V[G]$. The quotient
forcing here is the fixed ground-model set of Sacks trees, rather
than the collection of all perfect trees in $M_\alpha$.

We will use
\begin{equation}\label{eq:coordinate-new}
 g_\alpha\notin M_\alpha.
\end{equation}
Indeed, for any $y\in2^\omega\cap M_\alpha$, the ground trees whose
branch spaces omit $y$ are dense in $\SSacks^V$, as computed in
$M_\alpha$. Given a ground tree, restrict it to one of two
incompatible finite nodes not followed by $y$. This restriction is
still a ground tree. The coordinate generic meets this dense set
and differs from $y$. In particular, $g_\alpha\ne g_\beta$ when
$\alpha\ne\beta$, since $g_\beta\in M_\alpha$.

\subsection{Cardinals and the two thinning arguments}

\begin{lemma}\label{lem:cardinals}
The forcing $\PP$ preserves $\omega_1$ and $\kappa$, satisfies the
$\kappa$-chain condition, and forces $\cc=\kappa$. In $V$, every
family $(S_\xi)_{\xi<\kappa}$ of countable subsets of $\kappa$
has a subfamily of size $\kappa$ forming a $\Delta$-system.
\end{lemma}
\begin{proof}
First,
\[
 \mu^{\aleph_0}
 =(2^{\aleph_0})^{\aleph_0}
 =2^{\aleph_0}=\mu.
\]
The cardinal $\kappa=\mu^+$ is regular and greater than $\omega_1$.
There is a club $D\subseteq\kappa$ such that
$S_\xi\subseteq\delta$ whenever $\xi<\delta\in D$.
For $\delta$ in the stationary set
\[
 D\cap\{\delta<\kappa:\operatorname{cf}(\delta)=\omega_1\},
\]
the countable set $S_\delta\cap\delta$ is bounded in $\delta$.
Pressing down gives a stationary set on which these intersections
are all contained in one fixed $\beta<\kappa$. There are at most
$|\beta|^{\aleph_0}+\aleph_0\leq\mu$ possible countable subsets of
$\beta$. Since the nonstationary ideal on the regular cardinal
$\kappa$ is closed under unions of fewer than $\kappa$ sets, thin
to a stationary set on which
$S_\delta\cap\delta=R$ is fixed. If $\delta<\varepsilon$ are in
this set, then $S_\delta\subseteq\varepsilon$, and consequently
\[
 S_\delta\cap S_\varepsilon=R.
\]
This proves the asserted $\Delta$-system lemma.

Apply it to the supports of $\kappa$ conditions. On the countable
root there are at most $\mu^{\aleph_0}=\mu$ possible sequences of
Sacks trees. Thin to $\kappa$ conditions that agree on the root.
Any two are compatible, by amalgamating their trees on the disjoint
petals and keeping the common root trees. Thus $\PP$ is $\kappa$-cc, which preserves
$\kappa$ as a regular cardinal. Countable covering from
\cref{lem:reading} preserves $\omega_1$: a countable enumeration
of $(\omega_1)^V$ would have its range inside a ground-model
countable set of ordinals.

There are exactly $\kappa$ ground-model countable subsets of
$\kappa$. Every such subset is bounded, and below each
$\gamma<\kappa$ there are at most $\mu^{\aleph_0}=\mu$ choices;
singletons give the reverse inequality. On an enumerated countable
support there are at most $\mu$ choices of trees and continuous
reading codes. Hence the ground collection of records consisting
of a support, its trees, and a continuous binary-real reading has
size at most $\kappa$. By \cref{lem:reading}, interpreting these
records at the generic branches produces every real in $V[G]$.
It follows that $\cc\leq\kappa$. The distinct reals
$(g_\alpha)_{\alpha<\kappa}$ give the reverse inequality.
\end{proof}

The same counting permits every later thinning by a countable
matrix of trees or real codes: there are at most $\mu$ colors,
and a family of size $\kappa$ has a color class of size $\kappa$.
Also, the ground forcing $\SSacks^V$ has size $\mu$ in $V$ and
size strictly below the preserved $\kappa$ in each relevant
intermediate or final extension. This observation does not require
$\mu$ itself to remain a cardinal. Under ground-model CH,
$\omega_1$ and $\omega_2$ are preserved, so the resulting continuum
is $\omega_2$. In that case bounding also gives
$\dd=\omega_1$: the $\omega_1$ ground-model functions form a
dominating family in the extension.

\section{Coordinate recovery and exact predecessor sets}
\label{sec:recovery}

Work in the product extension described in \cref{sec:product}, and write
\[
 M_\alpha=V[G\mathbin{\upharpoonright}(\kappa\setminus\{\alpha\})].
\]
Factoring at one coordinate gives
$V[G]=M_\alpha[G_\alpha]$, where $G_\alpha$ is generic for
$\SSacks^V$ over $M_\alpha$. The factor is the set of ground-model
Sacks conditions, which has cardinality at most $\mu$ in the full
extension. It is not replaced by the collection of all perfect trees
of $M_\alpha$.

\subsection{Simultaneous recovery}

\begin{lemma}[Coordinate recovery]\label{lem:recovery}
Let $E\subseteq\kappa$ be countable in $V$, with a fixed ground-model
enumeration. If $u\in\Cantor$ belongs to none of the models $M_\alpha$
for $\alpha\in E$, then some real $d\in V$ satisfies
\[
 \bigoplus_{\alpha\in E}g_\alpha\leT u\oplus d.
\]
\end{lemma}
\begin{proof}
The hypothesis is a single forcing assertion. Indeed, the collection
of nice names for reals in each subproduct is a set in $V$, and its
evaluation gives a name for the reals of $M_\alpha$. The truth lemma
therefore supplies a condition forcing all the required nonmembership
statements at once. Below any such condition, use continuous reading
to represent $\dot u$ by a ground-model continuous map
\[
 F:K=\prod_{\beta\in S}K_\beta\longrightarrow\Cantor,
\]
where $S$ is countable in $V$, contains $E$, and each $K_\beta$ is a
nonempty perfect set. Enlarge the reading support when necessary.

For every $\alpha\in E$ and every nonempty basic rectangle in $K$,
there are two points in that rectangle which differ only at coordinate
$\alpha$ and have different $F$-images. To see this, suppose that no
such pair exists in one rectangle. Restrict the condition to that
rectangle and choose a fixed ground-model branch at coordinate $\alpha$.
Substituting this branch for the $\alpha$ input leaves $F$ unchanged.
The resulting ground-model reading uses no $\alpha$ coordinate and
therefore forces $\dot u\in M_\alpha$, a contradiction. We call the
established property \emph{local variation in coordinate $\alpha$}.

We refine by fusion so that the output determines the entire
$E$-projection. At a finite stage, protect finitely many splitting
fronts. A cell chooses one protected leaf at every coordinate currently
on the finite front. Consider two cells which choose different leaves
at some protected coordinate $\alpha\in E$. In the first cell choose
points $x,x'$ differing only at $\alpha$ with $F(x)\neq F(x')$.
In the second cell choose a point $y$ agreeing with these two points
at every coordinate where the two cells use the same leaf. This is
possible: at coordinate $\alpha$ the two cells use different leaves,
and at every shared leaf the prescribed values of $x$ and $x'$ agree.
At least one of $F(x),F(x')$ differs from $F(y)$.

Choose that first-cell point. Continuity supplies incompatible finite
output strings and finitely many input restrictions ensuring that the
first cell's image extends one output string and the second cell's image
extends the other. Where a leaf is shared, both chosen points give the
same input, so the restrictions can be imposed simultaneously. Prolong
these leaves, leaving all other protected leaves nonempty. We have made
the images of the two cells disjoint while preserving the finite front.

Treat every relevant pair of cells successively. The earlier separations
survive later restrictions. Repeat along a fusion schedule which brings
every coordinate of $E$ onto the fronts and splits every coordinate of
$S$ infinitely often. Let $K'$ be the limit perfect product. If two
points of $K'$ differ in their $E$-projections, a later protected front
places them in distinct leaves at some $\alpha\in E$. The corresponding
cell separation shows that their $F$-images differ. Consequently
\[
 F(x)=F(y)\quad\Longrightarrow\quad
 x\mathbin{\upharpoonright}E=y\mathbin{\upharpoonright}E
 \qquad(x,y\in K').
\]

This implication gives an explicit Turing reduction with a ground-model
parameter. For each bit of the enumerated $E$-projection, the images
under $F$ of its zero and one fibers are disjoint compact sets. There is
a finite output length separating these two compact sets, and a finite
table assigning the correct projection bit to each output prefix that
occurs. A real $d\in V$ can record these lengths and tables for all
projection bits. From $F(x)\oplus d$ the indicated bit is then obtained
by a finite lookup. The resulting reduction holds throughout $K'$.

Equivalently, these finite tables force the required reduction for the
generic tuple. Such a refinement exists below every condition forcing
the hypothesis, so density proves the assertion in $V[G]$.
\end{proof}

The parameter $d$ records finite inverse tables; it need not be computable.
The next argument uses exact predecessor sets to find a single middle
real to which this recovery lemma applies.

\subsection{One upper bound and a ground-model real}

\begin{lemma}\label{lem:oneplusground}
Under the hypotheses of \cref{thm:thirteen}, for every real $z$ there
are a countable $A\subseteq\kappa$ and a real $d\in V$ such that
\[
 z\leT b_A\oplus d.
\]
\end{lemma}
\begin{proof}
Continuous reading gives a ground-coded continuous map $h$ with
\[
 z=h((g_\alpha)_{\alpha\in E})
\]
on a compact product, where $E$ is countable in $V$. Enlarge $E$ to
be countably infinite. In $V$ partition $\kappa$ into pairwise disjoint
sets $J_\alpha$ of size $\kappa$, one for each $\alpha\in E$.
For each $\alpha$ we choose a countable $A_\alpha\subseteq J_\alpha$
which is not the exact trace of any real of $M_\alpha$ on that block.
Here the trace of $b$ on $J$ means
$\{\xi\in J:x_\xi\leT b\}$.

Fix $\alpha\in E$. If some $\xi\in J_\alpha$ has
$x_\xi\notin M_\alpha$, put $A_\alpha=\{\xi\}$. A real of
$M_\alpha$ cannot compute $x_\xi$, since Turing reducibility is
arithmetical and $M_\alpha$ contains every real computable from one
of its reals. This choice therefore has the required property.

It remains to treat the case where $x_\xi\in M_\alpha$ for every
$\xi\in J_\alpha$. The individual membership assertions do not by
themselves put the entire sequence in $M_\alpha$. Instead take, in
$M_\alpha$, an $\SSacks^V$-name $\dot X$ for the full family
$(x_\xi)_{\xi<\kappa}$. For $s\in\SSacks^V$ let
\[
 I_s=\{\xi\in J_\alpha:
       (\exists v\in\Cantor\cap M_\alpha)\
       s\Vdash_{\SSacks^V}\dot X(\xi)=\check v\}.
\]
The set $I_s$ and the function assigning its uniquely decided values
both belong to $M_\alpha$, by the forcing relation there. The truth
lemma, applied separately to each actual $x_\xi$, gives
\[
 J_\alpha=\bigcup_{s\in G_\alpha}I_s.
\]
The set of possible $s$ has cardinality at most $|\mu|^{V[G]}<\kappa$ in the
full extension, while $|J_\alpha|=\kappa$. Thus some $s\in G_\alpha$ has infinite $I_s$.
Take its first $\omega$ members in increasing order, denoted
$(\xi_{\alpha,n})_{n<\omega}$. Both this sequence and the sequence
$(x_{\xi_{\alpha,n}})_{n<\omega}$ belong to $M_\alpha$.
Set
\[
 A_\alpha=\{\xi_{\alpha,n}:g_\alpha(n)=1\}.
\]
If $b\in M_\alpha$ had this exact trace on $J_\alpha$, then
\[
 g_\alpha(n)=1\quad\Longleftrightarrow\quad
 x_{\xi_{\alpha,n}}\leT b.
\]
The right-hand side defines a real in $M_\alpha$, using the entire
sequence already present there and arithmetic absoluteness. This
would put $g_\alpha$ in $M_\alpha$, contradicting coordinate
independence.

Make these choices for all $\alpha\in E$ in $V[G]$, and let
$A=\bigcup_{\alpha\in E}A_\alpha$. This set is countable, and
$A\cap J_\alpha=A_\alpha$ by disjointness of the blocks. Exactness
of the predecessor pattern \eqref{eq:trace} now gives
\[
 b_A\notin M_\alpha\qquad(\alpha\in E).
\]
Apply \cref{lem:recovery} to $u=b_A$. It recovers the enumerated
$E$-projection from $b_A$ and a ground real. A further ground real
codes finite tables evaluating the continuous map $h$ on its compact
domain. Joining the two ground reals gives the required $d$.
\end{proof}

The set $A$ in this lemma may be new. This is why exactness is needed
for all countable subsets in the extension. By contrast, the twelve
upper bounds used to eliminate the ground parameter will be indexed
by ground-model countably infinite subsets.

\section{Matching continuous readings}\label{sec:matching}

We next prove the statement that removes the ground-model parameter.

\begin{proposition}[Twelve upper bounds]\label{prop:twelve}
In $V[G]$, let $(x_\xi)_{\xi<\kappa}$ be distinct reals. Suppose that
for every ground-model countably infinite $A\subseteq\kappa$ a real
$b_A$ computes each $x_\xi$ with $\xi\in A$. For every $d\in\Cantor\cap V$
there are twelve such sets $A_0,\ldots,A_{11}$ with
\[
 d\leT\bigoplus_{j<12}b_{A_j}.
\]
\end{proposition}

Fix names for these families, a condition forcing the hypotheses, and
$d\in\Cantor\cap V$. We construct a condition forcing the conclusion
below an arbitrary stronger condition $p$. All choices in the construction
take place in $V$.

\subsection{The first thinning}
For each $\xi<\kappa$, choose $p_\xi\leq p$ continuously reading
$\dot x_\xi$ on a countable support $S_\xi$ containing $\supp(p)$.
By the $\Delta$-system argument in \cref{lem:cardinals}, thin to
$\kappa$ indices with common root $R_0$, identical trees on $R_0$,
and disjoint petals $S_\xi\setminus R_0$.

Number each petal by a finite initial segment of $\omega$ or by $\omega$.
There are at most $\mu$ possibilities for its length, its sequence of
trees, and its continuous reading together with the root input. Thin again
so these codes agree. The petals are nonempty: otherwise two compatible
conditions would give the same reading for two distinct $x_\xi$.

Partition the remaining indices into $\kappa$ disjoint countably infinite
blocks $A_j=\{\xi_{j,i}:i<\omega\}$. Amalgamating the $p_{\xi_{j,i}}$
within a block gives a condition, since the root conditions agree and
the petals are disjoint. Strengthen it to $q_j$ continuously reading
$\dot b_{A_j}$ and natural-number names $\dot e_{j,i}$ witnessing
\begin{equation}\label{eq:reductionnames}
 \Phi_{\dot e_{j,i}}^{\dot b_{A_j}}=\dot x_{\xi_{j,i}}
 \qquad(i<\omega).
\end{equation}

\subsection{The second thinning}
Include all supports from a block in the support of $q_j$.
Thin these supports to a $\Delta$-system of size $\kappa$ with root
$R\supseteq R_0$ and identical coordinate trees on $R$.
We may arrange that the original petals avoid $R$ as follows. Color
each block by the subset of $R$ belonging to
$\bigcup_i S_{\xi_{j,i}}$. There are at most $2^{\aleph_0}=\mu$ colors.
Thin to $\kappa$ blocks of one color. If a coordinate $\alpha\in R$
belongs to an original support in one such block, it belongs to an
original support in every such block. Comparing two distinct blocks and
using first-stage separation gives $\alpha\in R_0$.
Thus, writing $P_j=\supp(q_j)\setminus R$, we have
\[
 T_{j,i}:=S_{\xi_{j,i}}\setminus R_0\subseteq P_j.
\]
This is the root-membership coloring used in the formal second thinning.

Thin once more so that the entire countable matrix of strengthened
$q_j$-trees on the numbered $T_{j,i}$ agrees across blocks. There are
only $\mu$ possible matrices. Select twelve blocks and amalgamate their
conditions. Let $K$ be the resulting compact product. An input consists
of a root value $r$ on $R$ and private values $v_j$ on the disjoint $P_j$.
Using the common numberings to identify corresponding $T_{j,i}$, write
the continuous readings as
\begin{equation}\label{eq:matchedreadings}
 \begin{aligned}
 x_{\xi_{j,i}}&=X_i(r,v_{j,i}),\\
 b_{A_j}&=B_j(r,v_j),&
 e_{j,i}&=E_{j,i}(r,v_j),
 \end{aligned}
\end{equation}
where $v_{j,i}$ is the restriction to $T_{j,i}$. The function $X_i$ and
the domains of its matching private coordinates are the same for every
$j$. The functions $B_j$ and $E_{j,i}$ may differ. Compactness makes
the range of each $E_{j,i}$ finite.

\begin{lemma}[Correctness and dense disagreement]\label{lem:truth}
The readings in \eqref{eq:matchedreadings} have the following properties.
\begin{enumerate}
\item At every point, every convergent computation of
$\Phi_{E_{j,i}}^{B_j}(m)$ has value $X_i(r,v_{j,i})(m)$.
\item For $j\ne j'$ and fixed $i$, the selected programs with oracles
$B_j,B_{j'}$ have a finite disagreement on a dense open subset of the
product on $R\cup P_j\cup P_{j'}$. One may simultaneously demand
correct convergence of both programs at any prescribed input $m$.
\end{enumerate}
\end{lemma}
\begin{proof}
A convergent wrong answer has a finite open witness after fixing the
continuous selector, the finite oracle use, and the corresponding bit
of $X_i$. It would contradict \eqref{eq:reductionnames}.
For the second assertion, the condition forces the two selected programs
to be total and their output reals to be distinct. Correct convergence
at a specified input and a witnessed disagreement constitute an open
assertion. Apply \cref{lem:open} to the product of the coordinates used.
\end{proof}

\begin{remark}
The hypotheses used in this section are distinctness of the bottom reals
and the forward coding requirements. The exported formal application
\Code{Sacks.Matching.second_part} takes a complete exact-trace pattern
as input; its proof uses these weaker consequences. The abstract coding
theorem is stated separately in terms of the readings it actually uses.
\end{remark}


\section{Coding a real by twelve oracles}
\label{sec:coding-twelve}

We isolate the topological argument used to remove the ground-model
parameter from the recovery reduction.  Its hypotheses distinguish
correctness of a convergent computation from the availability of a
convergent computation.  This distinction is essential: the diagonals
used below need not contain generic points.

To pass from the matched product $K$ of \cref{sec:matching} to the
coordinates used here, index the twelve blocks by triples
$(r,\epsilon,\eta)\in\{0,1,2\}\times\{0,1\}^2$, with $\eta$ giving
the two sides of a pair.  Enumerate the union of their countable
supports, padding with unused Cantor factors if necessary, and
parameterize every perfect coordinate set by a homeomorphism from
$2^\omega$.  Use the same homeomorphism on corresponding matched
coordinate sets, which are identical by the second thinning.
Coordinates in $R$, together with unused parameters, have common
owner $*$; coordinates in
$P_{(r,\epsilon,0)}\cup P_{(r,\epsilon,1)}$ have owner
$(r,\epsilon)$.  For matching index $i$, exchange the corresponding
coordinates of $T_{(r,\epsilon,0),i}$ and
$T_{(r,\epsilon,1),i}$, fixing all others.  These exchanges give the
involutions below, and disjointness of the original petals gives
\eqref{eq:coding-disjoint}.  Composing
\eqref{eq:matchedreadings} with the parameterizations gives the oracle,
selector, and bottom readings used here.  Their finite locality follows
from continuity and compactness, their diagonal agreement follows from
the identical matched readings, and \cref{lem:truth} supplies finite-run
correctness and dense disagreement.

\subsection{Matched coordinates and finite computations}

Put $\mathcal X=(2^\omega)^\omega$ and
\[
  \mathcal S=\{0,1,2\}\times\{0,1\}.
\]
An element $s\in\mathcal S$ specifies one pair of oracles.  The first
component specifies one of three groups, and the second is the label
that the decoder will output.  There are two sides, indexed by
$\eta\in\{0,1\}$, in each pair, so altogether there are twelve oracles.

The coordinates of $\mathcal X$ have owners
\[
  \rho:\omega\longrightarrow\mathcal S\cup\{*\}.
\]
Coordinates with owner $*$ are common to every pair.  For $s\in\mathcal S$
let $J_s=\{c:\rho(c)=*\text{ or }\rho(c)=s\}$.  For every $s$ and
$i\in\omega$ we have an involution $\theta_{s,i}$ of $\omega$.  We require
\begin{align}
  \theta_{s,i}(c)\ne c&\ \Longrightarrow\ \rho(c)=s,
       \label{eq:coding-owner}\\
  \theta_{s,i}(c)\ne c\text{ and }\theta_{s,j}(c)\ne c
       &\ \Longrightarrow\ i=j.
       \label{eq:coding-disjoint}
\end{align}
Thus the coordinates moved by different matching indices are disjoint.
The associated diagonal is
\[
  D_{s,i}=\{x\in\mathcal X:(\forall c)\ x_c=x_{\theta_{s,i}(c)}\}.
\]
Neither the ownership function nor the involutions need be computable.
They are used in the construction, not by the decoder.

Write $x\equiv_N y$ if $x_c\upharpoonright N=y_c\upharpoonright N$ for
every $c<N$.  Write $x\equiv_{s,N}y$ if the same agreement is required
only for $c<N$ in $J_s$.  Suppose we are given oracle readings
$B_s^\eta:\mathcal X\to2^\omega$, program selectors
$E_{s,i}^\eta:\mathcal X\to\omega$, and bottom readings
$Y_{s,i}^\eta:\mathcal X\to\omega^\omega$.  We impose the following
conditions.
\begin{enumerate}
\item For each $s$ and $w$ there is $N$ such that
  $x\equiv_{s,N}y$ implies
  $B_s^\eta(x)\upharpoonright w=B_s^\eta(y)\upharpoonright w$ for both
  sides $\eta$.  For each $s,i$ there is $N$ such that
  $x\equiv_{s,N}y$ implies
  $E_{s,i}^\eta(x)=E_{s,i}^\eta(y)$ for both sides.
\item If $x\in D_{s,i}$, then
  $Y_{s,i}^0(x)=Y_{s,i}^1(x)$.
\item Every convergent selected computation is correct: if
  \[
     U^{B_s^\eta(x)}(E_{s,i}^\eta(x),m,t)=v,
  \]
  then $Y_{s,i}^\eta(x)(m)=v$.
\item In every basic neighborhood there is a selected finite
  disagreement.  More precisely, for every $s,i,x,N$ there exist
  $y\equiv_N x$, an input $m$, and a stage $t\ge m$ such that
  \[
    U^{B_s^0(y)}(E_{s,i}^0(y),m,t)\quad\hbox{and}\quad
    U^{B_s^1(y)}(E_{s,i}^1(y),m,t)
  \]
  are defined and unequal.
\end{enumerate}
Here $U$ is a fixed effective bounded simulator.  We use a simulation
in which stage $t$ consults only the first $t$ oracle bits and a defined
output persists at later stages.  Such a simulation is obtained by
enumerating finite oracle transcripts, testing them in a fixed
computable order, and retaining the first accepted output.  The
selected indices certify genuine reductions, so all their accepted
outputs are correct.  In the forcing application the bottom readings
are binary, but the argument does not require this restriction.

The first condition is the finite form of continuity together with
dependence only on the common coordinates and the indicated pair.
In particular each selector $E_{s,i}^\eta$ has finite range: a
sufficiently large finite square of input bits determines its value.
No totality assumption is made on any diagonal.

For fixed indices $e,f$, define $\tau_{s,e,f}(x)$ to be the least
stage $t$ such that, for some $m\le t$, the two simulations
\[
   U^{B_s^0(x)}(e,m,t),\qquad U^{B_s^1(x)}(f,m,t)
\]
are defined and unequal; put $\tau_{s,e,f}(x)=\infty$ if there is no
such stage.  For a cutoff $K$, an \emph{event at stage $t$} in pair
$s$ means
\begin{equation}
  \operatorname{ev}_s(K,t;x)
  \quad\Longleftrightarrow\quad
  (\exists e,f\le K)\ \tau_{s,e,f}(x)=t.
  \label{eq:coding-event}
\end{equation}
Every test in \eqref{eq:coding-event} is a bounded effective test of
the two oracles.  For fixed $s,i,K,H$, all event tests through $H$,
together with both selectors $E_{s,i}^\eta$, are determined by
$x\equiv_{s,N}y$ for some finite $N$.

Using first disagreement times is necessary: a previously observed
disagreement contributes only once for that ordered pair of programs.
On the other hand, when $x\in D_{s,i}$ the two selected indices have
no disagreement at any stage, by conditions \textup{(ii)} and
\textup{(iii)}:
\begin{equation}
  \tau_{s,E_{s,i}^0(x),E_{s,i}^1(x)}(x)=\infty.
  \label{eq:coding-diagonal-soundness}
\end{equation}
This conclusion uses only correctness of finite computations.

\subsection{Preserving leaves and delaying an event}

A finite box consists of nonempty clopen sets $C_c\subseteq2^\omega$
and protected lengths $h_c$, with $C_c=2^\omega$ and $h_c=0$ outside
a finite set of coordinates.  Its points form $\prod_c C_c$.
The leaves at coordinate $c$ are the nonempty sets
$C_c\cap[\sigma]$, where $|\sigma|=h_c$.  A refinement shrinks each
$C_c$, never decreases $h_c$, and retains an extension of every
previously protected prefix.  A \emph{prolongation} keeps the protected
lengths fixed.  It may narrow a chosen leaf around a point while
leaving the other leaves unchanged.

A split increases $h_c$ beyond both a clopen determination length for
$C_c$ and the previous $h_c$.  Every old leaf then contains at least
two new protected leaves.  Only finitely many coordinates are changed
at a finite stage.  A local operation for pair $s$ changes only
coordinates in $J_s$.  Common coordinates may therefore be refined
during any local operation.

\begin{lemma}[Reserve, prepare, and finish]
\label{lem:coding-gap}
For every finite box and pair $s$, the following operations are
available in the stated order.
\begin{enumerate}
\item One can reserve a matching index $i$ and a finite lower cutoff
  $k$.
\item Given any $K\ge k$, one can prolong the box locally for $s$
  and obtain a number $M$.
\item Given any $H\ge M$, one can prolong the box locally for $s$
  and obtain $N>H$ such that, at every point $x$ of the resulting box
  and for every $k\le K'\le K$,
  \begin{align*}
    &\neg\operatorname{ev}_s(K',t;x)
         &&\text{for }M<t\le H,\\
    &\operatorname{ev}_s(K',t;x)
         &&\text{for some }H<t\le N.
  \end{align*}
\end{enumerate}
Between these operations, arbitrary refinements of common coordinates
and of coordinates belonging to other pairs are allowed.  Once
obtained, the conclusion of the last operation is preserved by every
further restriction.
\end{lemma}

\begin{proof}
Each coordinate belongs to the support of at most one of the
involutions $\theta_{s,i}$, by \eqref{eq:coding-disjoint}.  Since only
finitely many coordinates have changed, choose $i$ such that every
coordinate moved by $\theta_{s,i}$ is untouched.  All these
coordinates have the full Cantor space as their domain and protected
length zero.  Choose $k$ bounding both selectors $E_{s,i}^\eta$ on
$\mathcal X$.  This completes the reservation.

For preparation, maintain equal domains on each matching pair of
coordinates, with protected length zero.  There are only finitely many
cells on the common coordinates and the coordinates of pair $s$.
Every such cell meets $D_{s,i}$: matching coordinates are unsplit and
have equal nonempty domains.

Process each cell and each ordered pair $e,f\le K$ successively.
If some point in the diagonal part of the current cell has a finite
value $\tau_{s,e,f}=t$, prolong the leaves around that point so as to
preserve the bounded computation witnessing this first event.
On matching coordinates use identical restrictions on the two
sides, including a coordinate's mate whenever it is needed.
If there is no such point, every point in the diagonal part of the
cell has $\tau_{s,e,f}=\infty$.  Earlier decisions survive subsequent
restrictions.  Equal unsplit matching domains are preserved, so later
cells still meet the diagonal.  Let $M$ bound the finitely many times
witnessed during this process.  Then
\begin{equation}
 x\in D_{s,i}\cap\prod_c C_c,\quad e,f\le K
 \quad\Longrightarrow\quad
 \tau_{s,e,f}(x)\le M\text{ or }\tau_{s,e,f}(x)=\infty.
 \label{eq:coding-prepared}
\end{equation}
Only after obtaining $M$ are we given $H$.

Choose a finite input bound determining the two selectors and all
event tests for $e,f\le K$ through stage $H$.  Narrow matching
coordinates identically far enough that their inputs agree through
that bound, without requiring agreement afterward.  This can be
done while preserving every protected leaf, because the matching
coordinates still have protected length zero.

Define
\[
  (\delta x)_c=x_{\min\{c,\theta_{s,i}(c)\}}.
\]
For any point $x$ of the new box, $\delta x$ lies in the previous box
and in $D_{s,i}$.  Moreover $x$ and $\delta x$ give the same selected
indices and the same event tests through $H$.  Equation
\eqref{eq:coding-prepared} therefore rules out every event in
$(M,H]$ for indices at most $K$.  Equation
\eqref{eq:coding-diagonal-soundness} also shows that the currently
selected pair of programs has no disagreement at or before $H$.

Finally consider the finitely many cells of the new box.  Each is a
nonempty open subset of the original product.  Condition \textup{(iv)} provides
a point in it at which the selected programs disagree.  Prolong
finitely many leaves to retain the selectors and a finite
disagreement witness.  Process the cells successively, preserving
all earlier decisions, and take a common finite upper bound $N>H$
on their first disagreement times.  At every resulting point the
selected indices are at most $k$, so each cutoff between $k$ and
$K$ detects an event in $(H,N]$.

Restrictions on other pairs leave the matching domains unchanged;
restrictions on common coordinates preserve all the displayed
universal assertions.  This proves the stated preservation properties.
\end{proof}

\subsection{Three groups and two previous times}

Given the twelve oracles and two initial natural numbers
$t_{-2}<t_{-1}$, the decoder proceeds as follows.  In round $n$ it
uses the two pairs
\[
  s=(n\bmod3,0),\qquad s=(n\bmod3,1)
\]
with cutoff $t_{n-2}$, and searches for
\begin{equation}
  t_n=\min\{t>t_{n-1}:
       \operatorname{ev}_{(n\bmod3,\epsilon)}(t_{n-2},t)
       \text{ for some }\epsilon\in\{0,1\}\}.
  \label{eq:coding-decoder}
\end{equation}
It outputs the label $\epsilon$ of the first pair with an event.
For arbitrary inputs ties are broken in favor of zero.  The
construction below excludes a tie at every decoded round.

Let $\mathcal D(\vec B;a,b,n,h)$ be the bounded version: start with
$t_{-2}=a$, $t_{-1}=b$, attempt rounds $0,\ldots,n$, and search only
stages at most $h$ in every round.  Return the last label if all
rounds finish, and return no answer otherwise.  For fixed $a,b$ this
is a bounded effective computation.  It reads only the first $h$
bits of each oracle.  Increasing $h$ cannot change an answer already
obtained, since each completed round used the first eligible event.

\begin{theorem}[Coding with twelve oracles]
\label{thm:coding-twelve}
Under the hypotheses above, for every $d\in2^\omega$ there exist
nonempty perfect sets $P_c\subseteq2^\omega$, integers $a<b$, and
bounds $h(n)$ such that, for every $x\in\prod_cP_c$ and every $n$,
\[
  \mathcal D(\vec B(x);a,b,n,h(n))=d(n).
\]
Every answer returned with any other finite bound is also $d(n)$.
Consequently, one Turing functional, with $a,b$ built into its
program, computes $d$ from the join of the twelve oracle readings
at every point of this perfect product.
\end{theorem}

\begin{proof}
Actual decoder times need not be constant on the product.  We
construct closed intervals $[l_s,u_s]$ containing $t_s$ uniformly.
For the use of a group at round $s$, let $k_s$ be a common upper
bound on the two lower cutoffs obtained by reservation, and let
$M_s$ be a common upper bound on their preparation bounds.  The
two pairs are prepared with upper cutoff $u_{s-2}$.  We maintain
\begin{equation}
    k_s\le l_{s-2},\qquad M_s\le l_{s-1}.
    \label{eq:coding-clock-invariants}
\end{equation}
Thus the actual cutoff $t_{s-2}$ is permitted by
Lemma~\ref{lem:coding-gap}, and the decoder ignores all stages at
or below $M_s$.

Reserve both pairs of group zero, choose $t_{-2}\ge k_0$, and
prepare them with upper cutoff $t_{-2}$.  Reserve both pairs of
group one.  Choose
\[
 t_{-1}>\max\{t_{-2},M_0,k_1\},
\]
and use singleton intervals for the two initial times.

At the beginning of round $n$, group $n\bmod3$ is prepared, group
$(n+1)\bmod3$ is reserved, and group $(n+2)\bmod3$ is free.
First prepare group $n+1$ with upper cutoff $u_{n-1}$, obtaining
$M_{n+1}$, and reserve group $n+2$, obtaining $k_{n+2}$.  These
operations do not change the private coordinates of the group
about to finish.  Choose
\[
  H\ge\max\{u_{n-1},M_{n+1},k_{n+2}\}.
\]
Finish the pair labeled $d(n)$ in the current group with this $H$,
obtaining its upper event bound $N>H$.  Finish the other pair with
$N$ in place of $H$.  Its own later upper bound is immaterial.

For every point of the resulting box, the actual previous time
lies between $M_n$ and $H$, and the actual cutoff is between
$k_n$ and $u_{n-2}$.  The desired pair has no event after the
previous time through $H$, and has an event in $(H,N]$.  The other
pair has no event after the previous time through $N$.  Hence
\eqref{eq:coding-decoder} terminates, gives label $d(n)$ without
a tie, and has its new time in
\[
  [l_n,u_n]=[H+1,N].
\]
The choice of $H$ gives
$M_{n+1}\le l_n$ and $k_{n+2}\le l_n$, exactly the next bounds
needed in \eqref{eq:coding-clock-invariants}.

After finishing this round, split every common coordinate $c\le n$
and every coordinate $c\le n$ whose owner belongs to the current
group.  Increase the protected lengths beyond $n$ and beyond the
clopen determination lengths.  Leave the private coordinates of
the prepared and reserved groups unchanged.  Thus their pending
operations remain available.  The group just finished is free
for a new reservation on its next use.

Let $P_c$ be the intersection of the successive clopen domains at
coordinate $c$.  Every protected leaf retains a descendant at
every later stage, and the protected lengths tend to infinity.
Compactness gives an extension in the intersection of every
protected prefix.  Each coordinate is split infinitely often,
so each such prefix has two incompatible later extensions.
Therefore $P_c$ is nonempty, closed, and has no isolated points.

All finite-round conclusions persist on $\prod_cP_c$.
Induction on $n$ gives the specified decoder output with bound
$h(n)=u_n$.  All earlier decoder times are at most $u_n$, so this
single bound suffices for the first $n+1$ rounds.  If a different
bound produced an answer, increase both bounds to their maximum;
stability of the bounded decoder forces the two answers to agree.
Finally, search bounds $0,1,2,\ldots$ until an answer is obtained.
This search terminates for each bit and is correct.  It needs no
information about the perfect product, the selectors, the
matching coordinates, or the bounds $h(n)$.
\end{proof}

\subsection{Passing back to forcing}

The preceding argument is applied inside the ground model.
Each coordinate of a countable reading product is parameterized
by a homeomorphism from $2^\omega$ onto its perfect coordinate
condition; matched copies of the same tree use the same
parameterization.  The sets $P_c$ of
Theorem~\ref{thm:coding-twelve} therefore pull back to a stronger
countable-support product condition.

For completeness, the transfer to names can be checked using
only finite oracle information.  Fix $n$, and take any nonzero
Boolean condition below this stronger condition that decides
the first $h(n)$ bits of the twelve oracle names.  Refine it to
a product condition, choose a point in that condition, and lift
its coordinates to the parameter product.  Soundness of the
continuous readings identifies the decided prefixes with the
prefixes of the twelve readings at the lifted point.  The
bounded decoder uses only those prefixes, so it returns $d(n)$.
Thus the stronger condition forces the asserted reduction.
This argument does not assume that all branches in an extension
were already ground-model points.

The twelve middle names and the two initial integers can depend
on the prescribed ground real and on the starting condition.
The construction is available below every starting condition,
which is precisely the density needed for the application.  It
does not require one tuple of twelve names to compute all ground
reals simultaneously.

\section{The finite-cover theorem and independence}\label{sec:finish}

\begin{proof}[Proof of \cref{prop:twelve}]
The preceding section applies to the readings obtained in
\cref{sec:matching}. Its limit is a ground-model product condition,
because the prescribed real $d$ and every step of the construction
belong to $V$. Every coordinate is split infinitely often, and every
retained leaf has descendants. The decoder works on the whole reading
product and uses only the twelve upper-bound oracles and two fixed
natural numbers. The construction is available below an arbitrary
stronger $p$, proving the proposition by density.
\end{proof}

\begin{proof}[Proof of \cref{thm:thirteen}]
Given $z$, \cref{lem:oneplusground} supplies $A$ and a ground real $d$
with $z\leT b_A\oplus d$. Apply \cref{prop:twelve} to $d$ and the
same families restricted to ground-model countably infinite sets. The
join of $b_A$ and those twelve bounds computes $z$.
Any common upper bound of finitely many reals computes their ordinary
finite join, giving the final formulation of the theorem.
\end{proof}

The quantifiers in this application are worth making explicit. For each
fixed $d\in V$, the construction gives a ground-model dense set of
conditions forcing that \emph{some} twelve blocks compute $d$. The blocks
and the program may depend on $d$ and on the starting condition. In the
extension the conclusion holds for every ground-model real simultaneously,
so it applies to the parameter selected by \cref{lem:oneplusground}.
No uniform choice of blocks over all $d$ is asserted or needed.

\begin{proof}[Proof of \cref{thm:main}]
The positive direction follows from \cref{pos:theorem:aleph-one}:
every locally countable order of size at most
$\aleph_1$ embeds, so $\CH$ implies $\SE$.
For the negative direction, \cref{lem:cardinals} gives $\cc=\kappa$ in
the product extension. Apply \cref{thm:thirteen} and
\cref{lem:obstruction} to $P_\kappa$.

For relative consistency, the countably closed forcing of
\cref{pos:proposition:collapse} gives the positive model. The Sacks
product gives the negative model, with $\cc=\omega_2$ when its ground
model satisfies CH. Both are set-forcing constructions over models
of ZFC. The forcing theorem, in its usual syntactic relative-consistency
form, yields
\[
 \Con(\ZFC)\ \Longrightarrow\
 \Con(\ZFC+\SE)\ \text{ and }\ \Con(\ZFC+\neg\SE).
\]
Only consistency of ZFC is required; existence of a transitive model of
ZFC is not an additional hypothesis.
\end{proof}

\section{Two order-theoretic consequences}\label{sec:consequences}

\begin{corollary}\label{cor:selfembedding}
In the product extension of \cref{thm:main}, every order embedding
$f:\DT\to\DT$ has cofinal range. Under CH there is an order embedding
of $\DT$ into itself with noncofinal range. Thus the existence of such
a noncofinal self-embedding is independent of ZFC, relative to its
consistency.
\end{corollary}
\begin{proof}
By the height-two embedding theorem
\cite{KumarRaghavan2021,HiguchiLutz2023}, there are degrees
$a_\xi$ and $c_A$ realizing all exact countable predecessor patterns
on $\cc$ bottom points. Apply $f$ and choose real representatives.
\Cref{thm:thirteen} implies that each degree is below a finite join of
members of the range of $f$. If these members are
$f(c_1),\ldots,f(c_k)$, then
\[
 \bigvee_{i=1}^k f(c_i)\leT
 f\left(\bigvee_{i=1}^k c_i\right).
\]
Hence the range is cofinal.

Under CH, apply the $\aleph_1$ embedding theorem to the disjoint union
of $\DT$ and an isolated point. Restrict the resulting embedding to
$\DT$. The image of the isolated point is below no member of this
range, which is therefore noncofinal.
\end{proof}

\begin{corollary}\label{cor:usl}
Relative to the consistency of ZFC, it is independent of ZFC whether
every locally countable upper semilattice of size at most $\cc$
embeds as a partial order into $\DT$.
\end{corollary}
\begin{proof}
The positive direction follows from CH. In the negative model take
the upper semilattice of finitely generated lower sets of $P_\kappa$,
including the empty set, with union as join. It has size $\cc$.
A finitely generated lower set is countable, so it contains only
countably many finitely generated lower subsets; the semilattice is
locally countable. The map $p\mapsto\{q:q\leq p\}$ embeds
$P_\kappa$ into it. Thus it cannot embed, even as a partial order,
into $\DT$.
\end{proof}

\section{Formalization in Lean}
\label{sec:formalization}

The accompanying Lean~4 development~\cite{SrinivasanLean2026} formalizes the independence
argument through its first-order syntactic conclusion.  It includes
the language and axioms of set theory, the computation relation,
both Boolean-valued models, and the application of soundness.
It uses the Boolean-valued framework of
Flypitch~\cite{HanVanDoorn2020}, supplied as a Lean~4 port.

\subsection{Statement and interpretation}

Let \(T\) denote \Code{Sacks.Pure.ZFC}, and let
\(\varphi\) denote \Code{Sacks.Pure.conjecture}.
The language has equality and one binary membership symbol,
with no constant or function symbols.  The axioms are
extensionality, empty set, pairing, union, power set, infinity,
foundation, choice, and the separation and replacement schemes
with arbitrary finite parameter tuples.

The principal declaration, \Code{Sacks.sacks_embedding},
combines the interpretation of \(\varphi\) with
\[
 T\nvdash\varphi,\qquad T\nvdash\neg\varphi,
\]
and the syntactic consistency of both \(T+\varphi\) and
\(T+\neg\varphi\).
Provability means existence of a derivation in the formalized
classical first-order proof calculus.

The theorem \Code{Sacks.Pure.sets} identifies the two-valued
meaning of the same sentence with the assertion that every
partial order \(P\) of size at most \(2^{\aleph_0}\), with
countable principal lower sets, admits
\(f:P\longrightarrow\mathcal P(\omega)\) satisfying
\[
 p\leq q\quad\Longleftrightarrow\quad f(p)\leq_T f(q).
\]
Oracles are total characteristic functions.  The corresponding
Mathlib order embedding takes values in the range of total binary
oracles inside \texttt{TuringDegree}, restricting the target to
ordinary degrees of sets.  Both preservation and reflection are
required; join preservation is not.

The source first defines the statement with an arbitrary set
domain, using an injection into the reals for the size bound and
partial enumerations for local countability.  A total graph of real
representatives describes the embedding.  Padding with isolated
points relates this to the version whose domain is all reals.
The transformation \Code{Sacks.Pure.translate_value} eliminates
the extended language's five definable operations and verifies
preservation of Boolean truth values.  The theorem
\Code{Sacks.Pure.models} verifies the pure axioms directly.

\subsection{Computations and Boolean models}

Finite oracle transcripts are tested using Mathlib's universal
partial-recursive evaluator.  A program computes a binary real
when, for each input and each possible output bit, an accepting
transcript exists exactly when that bit is correct.
The files \Code{Oracle.lean} and \Code{Transcript.lean}
prove both directions of the comparison with Mathlib's relative
recursion.  Queries outside a finite partial oracle's domain
diverge.  The resulting theorem is
\Code{Sacks.TR_iff_turingReducible}.
The files \Code{Arith.lean} and \Code{MachineFormula.lean}
construct first-order graphs for the primitive recursive tests.
The computation relation is therefore fixed by the development,
rather than left as an uninterpreted parameter.

The negative Boolean algebra, \Code{Sacks.Matching.B}, is the
regular-open completion of the countable-support Sacks product
indexed by a set of cardinality \((2^{\aleph_0})^+\) in the
external ground universe.  Fusion, continuous reading,
coordinate recovery, both thinning arguments, and the decoder
are implemented in separate modules.  The abstract machine in
the topological argument is instantiated by the actual transcript
simulation.  Pointwise partial correctness and dense finite
disagreement are proved from the forced computations; totality
on the identified diagonal is not assumed.

The theorem \Code{Sacks.Matching.finite_cover} states that every
target real has thirteen middle images such that every common
Turing upper bound computes the target.  The explicit-join
version is \Code{Sacks.Matching.finite_join}, and the version
indexed by names of countable subsets is
\Code{Sacks.Matching.thirteen_sets}.
The formal obstruction uses tagged binary reals, with lists
instead of canonical subsets at the middle level.
Its exact height and its ordinary interpretation are checked
separately.

The positive algebra, \Code{Sacks.Collapse.B}, completes a
countably closed tree of countable initial sequences of reals.
The construction combines coherent embeddings of settled
countable downward closed suborders.  The ordinary
\(\aleph_1\) theorem and its CH consequence also appear as
\Code{Sacks.aleph_one} and \Code{Sacks.of_CH}.

The declarations \Code{Sacks.Pure.positive} and
\Code{Sacks.Pure.negative} establish opposite truth values for
the same pure sentence.  Boolean-valued soundness yields
\Code{Sacks.Pure.independence} and
\Code{Sacks.Pure.consistency}.
The ground-CH cardinal calculation is recorded separately in
\Code{Sacks.Codes.size_of_CH}, as explicit statements about
Boolean names.  The main independence proof assumes neither CH
nor cardinal preservation.

\subsection{Metatheory and scope}

The principal Lean theorem has no mathematical hypotheses.
This describes its type in Lean's external metatheory.
The inductive universe of Boolean-valued names lives one
universe level above the types indexing their members.
These resources permit the construction of models of the
first-order axioms and the stated consistency proofs.

The written forcing argument gives the conventional implication
\[
 \operatorname{Con}(\mathrm{ZFC})\Longrightarrow
 \operatorname{Con}(\mathrm{ZFC}+\varphi)\land
 \operatorname{Con}(\mathrm{ZFC}+\neg\varphi).
\]
The formalization directly proves the two target consistency
statements in Lean's metatheory.  It does not assert that ZFC
proves its own consistency, or formalize a transformation of
arbitrary supplied ZFC models from a consistency hypothesis.
The separate strengthening for orders of size at most the
dominating number in \cref{app:dominating}, and the two corollaries
in \cref{sec:consequences}, are written results outside the
supplied formalization.

\subsection{Correspondence with the paper}

The exposition follows the main interfaces of the source, although
it uses ordinary forcing notation and real representatives of degrees.
The following table gives the principal points of correspondence.

\begin{longtable}{@{}>{\raggedright\arraybackslash}p{0.29\textwidth}
 >{\raggedright\arraybackslash}p{0.66\textwidth}@{}}
\toprule
Mathematical construction & Principal Lean files and declarations\\
\midrule
\endfirsthead
\toprule
Mathematical construction & Principal Lean files and declarations\\
\midrule
\endhead
Coherent countable extensions &
\Code{Diagram.lean}, \Code{Extension.lean},
\Code{Schedule.lean}, \Code{AlephOne.lean}\\[4pt]
Positive Boolean model &
\Code{Collapse.lean}, \Code{Positive.lean};
\Code{Sacks.Collapse.yes}\\[4pt]
Product fusion and reading &
\Code{Product.lean}, \Code{Reading.lean},
\Code{Preservation.lean}\\[4pt]
Coordinate recovery and exact traces &
\Code{Recover.lean}, \Code{TraceFamily.lean}\\[4pt]
Two thinning arguments &
\Code{Delta.lean}, \Code{Blocks.lean},
\Code{Match.lean}, \Code{Witness.lean}\\[4pt]
Reserve, prepare, and finish &
\Code{Core.lean};
\Code{Observations.reserve}, \Code{Observations.prepare},
\Code{Observations.finish}\\[4pt]
Decoder and perfect product &
\Code{Core.lean}, \Code{Primitive.lean},
\Code{Joint.lean}; \Code{Readings.coding}\\[4pt]
Thirteen upper bounds &
\Code{Negative.lean}, \Code{Thirteen.lean};
\Code{Sacks.Matching.finite_join},
\Code{Sacks.Matching.thirteen_sets}\\[4pt]
Pure membership sentence &
\Code{Domain.lean}, \Code{Eliminate.lean},
\Code{Pure.lean}; \Code{Sacks.sacks_embedding}\\
\bottomrule
\end{longtable}

The paper also uses a set-indexed presentation of the obstruction
and an additional thinning to give common numberings to matching
petals. These changes simplify notation without changing the
finite-cover argument. \Cref{rem:lists} records the distinction
between the formal list presentation and the set presentation.

\subsection{Verification and reproducibility}

The archive pins Lean~\Code{4.30.0-rc2} and Mathlib revision
\begin{center}
\texttt{83a5988a25fdd78621774a57af7e1f5c55f24289}.
\end{center}
The required Flypitch4 sources and their license are included;
all further dependency revisions are recorded in the Lake
manifest.

The source snapshot reviewed for this paper is the archive
\Code{Sacks-Lean(1).zip}, identified by the SHA-256 digest
\begin{center}\small\ttfamily
e3f466d8667c505fdffec3dcc9b97265b63\\
ce864c0241d1d1e472af4815f8cc3.
\end{center}
The two lines are consecutive parts of one digest. The Lean formalization
is publicly available at
\begin{center}\small
\url{https://github.com/Keshav-Srinivasan-mathematician/sacks-embedding}.
\end{center}
The repository's
\href{https://github.com/Keshav-Srinivasan-mathematician/sacks-embedding/releases/tag/v1.0.0}
{version~1.0.0 release} provides a fixed publication reference.
The archive digest and pinned dependencies identify the precise source
snapshot reviewed here.

The full build, axiom audit, fresh kernel replay, and direct
dependency traversal were reproduced successfully.
The audit inspected \(7{,}185\) declarations, including
\(4{,}452\) theorems, across \(72\) project and bundled Flypitch
modules.  A separate traversal from the principal theorem
reached \(12{,}630\) constants, including \(7{,}634\) theorems.
Its only named axiom dependencies were \texttt{propext},
\Code{Classical.choice}, and \Code{Quot.sound}.
All \(82\) source and metadata checksums also passed.

The reproduction commands are
\begin{verbatim}
python3 verify.py --cache
lake env lean DependencyAudit.lean
\end{verbatim}
The first command checks hashes, builds, checks dependency
revisions, runs the axiom audit, and performs fresh replay.
The second traverses actual kernel constant types and bodies,
independently of stored axiom summaries.
Fresh replay uses Lean's own kernel in an empty environment;
it is independent of elaboration and tactics, while retaining
the same kernel implementation in the trusted foundation.
The universe and inductive-type rules belong to this foundation
and are not entries in the list of named axioms.

\appendix

\section{A separate bound in terms of the dominating number}
\label{app:dominating}

This appendix gives a further ZFC consequence of the column-diagram
method. It is independent of the negative forcing argument and is
not included in the Lean formalization accompanying this paper.

For \(g,h\in\omega^\omega\), write \(g\leq^*h\) if
\(g(n)\leq h(n)\) for all sufficiently large \(n\). The
\emph{dominating number} \(\mathfrak d\) is the least cardinality
of a family \(\mathcal D\subseteq\omega^\omega\) such that every
element of \(\omega^\omega\) is eventually dominated by a member
of \(\mathcal D\). In ZFC,
\(\aleph_1\leq\mathfrak d\leq\mathfrak c\).

\begin{theorem}
\label{dom:theorem}
Every locally countable partial order \(P\) of cardinality at most
\(\mathfrak d\) admits an assignment \((Y_p)_{p\in P}\) such that
\[
 p\leq q\ \Longrightarrow\ Y_p\leq_1Y_q
\]
and, for every finite \(F\subseteq P\),
\begin{equation}
 \bigl(\forall q\in F\;\;p\nleq q\bigr)
 \ \Longrightarrow\
 Y_p\nleq_T\bigoplus_{q\in F}Y_q .
 \label{dom:eq:avoidance}
\end{equation}
Here \(\leq_1\) denotes one-one reducibility. The empty join is
computable. In particular \(P\) embeds into the Turing degrees.
\end{theorem}

\subsection{An adaptive length selection lemma}

\begin{lemma}
\label{dom:lemma:lengths}
If \(\mathcal H\) is a family of fewer than \(\mathfrak d\)
functions \(H:\omega^{<\omega}\to\omega\), there is
\(l\in\omega^\omega\) such that, for every \(H\in\mathcal H\),
\begin{equation}
 l(n)>H(l\mathbin{\upharpoonright}n)
 \quad\text{for infinitely many }n.
 \label{dom:eq:lengths}
\end{equation}
\end{lemma}

\begin{proof}
For \(H\in\mathcal H\) and \(s\in\omega^{<\omega}\), consider
the tree of extensions \(t\) of \(s\) satisfying
\[
 t(n)\leq H(t\mathbin{\upharpoonright}n)
 \qquad(|s|\leq n<|t|).
\]
This tree has finite levels. Taking coordinatewise maxima gives
a function \(g_{H,s}\) bounding every infinite branch.
The family of these bounding functions has cardinality less than
\(\mathfrak d\). Choose \(l\) which is not eventually dominated
by any of them. If \eqref{dom:eq:lengths} failed for a particular
\(H\), a sufficiently long prefix \(s\) of \(l\) would make \(l\)
a branch of the corresponding tree, a contradiction.
\end{proof}

\subsection{The diagram decision property}

Use the column maps \(c_i\) and the free positions \(f(k)\) from
Section~\ref{pos:diagrams}. On each assigned down-set \(A\),
record one column equation for every strict comparison:
if \(a<b\), a chosen column of \(Y_b\) is equal to \(Y_a\).
Distinct equations with the same left-hand variable use distinct
columns. A \emph{true finite diagram} consists of finitely many
of these recorded equations and finitely many bit prescriptions
true of the assigned reals. Extra variables may be included.
A solution of the diagram is an arbitrary assignment of reals
to its variables satisfying these finite constraints.

An open set of finite arity is \emph{arithmetically open} if it
is a union of basic cylinders enumerated relative to
\(0^{(r)}\) for some \(r<\omega\). We maintain the following
property:
\begin{quote}
For every finite tuple \(\bar a\) from \(A\) and every
arithmetically open set \(U\) of the corresponding arity, either
\(Y_{\bar a}\in U\), or some true finite diagram excludes \(U\)
on this tuple: every solution of that diagram has its
\(\bar a\)-tuple outside \(U\).
\end{quote}
Repeated entries in \(\bar a\) are allowed. This property holds
on the empty domain and passes to increasing unions, since both
the tuple and any witnessing diagram have finite support.

We prove an extension lemma. Let \(A\) be an assigned down-set
with \(|A|<\mathfrak d\), and suppose that \(A\cup B\) is a
down-set, where \(B\) is a nonempty countable set of new points.
Fix an enumeration of \(B\). At any finite stage, let \(D\)
consist of finitely many legal column equations with left-hand
variables in \(B\), together with finitely many prescriptions
on bits of new variables. Require \(D\) to be consistent with
the actual old assignment.

Let \(\bar a_0\) list the distinct old variables occurring in
\(D\), and use formal variables \(\bar R\) for their values.
Trace the prescribed bits through \(D\). The traces ending at
old bits impose a finite conjunction \(L(\bar R)\), true of
\(Y_{\bar a_0}\); the other traces fix finitely many free new
bits. For each \(\bar R\) satisfying \(L\), all the solutions
on \(B\) have the form
\begin{equation}
 Z_D(\bar R,t),\qquad t\in2^\omega,
 \label{dom:eq:parametrization}
\end{equation}
where \(t\) lists the remaining free terminal bits in computable
order. There are infinitely many such bits, since the positions
\(f(k)\) are not left-hand sides of equations. The map \(Z_D\)
is computable and continuous. A finite prefix of \(t\)
amounts to finitely many additional bit prescriptions on \(B\).

A \emph{test} consists of an arithmetically open \(U\), a tuple
of \(k\) formal old entries \(\bar W\), and a fixed finite tuple
\(\bar b\) of indices in \(B\). It asks whether
\[
 (\bar W,Z_D(\bar R,t)_{\bar b})\in U.
\]
Coordinate permutations cover arbitrary mixed tuples. There
are countably many tests; each has one instance for every
choice of \(\bar W\) from \(A^k\).

\begin{lemma}[A trial deciding each instance at some finite length]
\label{dom:lemma:trial}
For any finite list of tests and any current diagram \(D\),
there is an arithmetical real \(t^*\) with the following property.
For each instance of each listed test, some finite prefix of
\(t^*\) either ensures membership in the test with the actual
old values, or, together with \(D\) and a true old finite
diagram, excludes that test for every solution. The length
of the prefix may depend on the instance.
\end{lemma}

\begin{proof}
An \emph{abstract old diagram} is a finite functional column
diagram with finite bit prescriptions, without an imposed order
on its variables. Cycles cause no difficulty: tracing still
strictly decreases bit indices. Consequently consistency of a
finite abstract diagram is decidable. Enumerate all pairs of
a listed test and an abstract old diagram \(E\) with
distinguished slots for \(\bar R,\bar W\). Allow arbitrary
additional variables and all identifications among these slots,
while keeping the slots in \(\bar R\) distinct.

Starting with the empty binary string \(s\), at each such pair
ask whether there are values of the old variables and a real
\(t\supseteq s\) satisfying
\begin{equation}
 E,\quad L(\bar R),\quad
 (\bar W,Z_D(\bar R,t)_{\bar b})\in U.
 \label{dom:eq:trial-query}
\end{equation}
A positive answer has a finite witness. Search through the
cylinders enumerated for \(U\), trace their bit requirements
through \(D\) and \(E\), and check consistency with the current
prefix \(s\). This search is computably enumerable relative
to one fixed finite jump, chosen to handle the finite list of
tests. One further jump decides whether the search succeeds.
If it succeeds, extend \(s\) to retain every required bit of
the witness for \(t\). After either answer append a bit,
say \(0\), so that lengths tend to infinity. The resulting
union \(t^*\) is arithmetical.

Fix a listed test. The set
\[
 V=\{(\bar R,\bar W):
       L(\bar R)\ \text{and}\
       (\bar W,Z_D(\bar R,t^*)_{\bar b})\in U\}
\]
is arithmetically open. Consider an actual instance
\((Y_{\bar a_0},Y_{\bar a})\). If it belongs to \(V\),
continuity gives a finite prefix of \(t^*\) ensuring membership
in \(U\) with these old values.

Otherwise the old diagram decision property supplies a true
finite diagram \(E_0\) excluding \(V\) on this old tuple.
Include the distinguished slots with their actual
identifications. An abstract copy of this diagram appeared
in the trial enumeration. Its query
\eqref{dom:eq:trial-query} must have had a negative answer.
Indeed, a positive answer would have retained a finite
witness in the final \(t^*\). The witness's old bit
assignments extend to a solution of \(E_0\) and \(L\), and
the same old solution, together with \(t^*\), would then give
membership in \(V\), contradicting exclusion.

Thus the prefix \(s\) present before that negative answer,
together with \(E_0\) and \(D\), excludes \(U\) for every
solution. This is the required negative decision.
\end{proof}

\subsection{Choosing actual prefixes and extending the assignment}

Enumerate the tests, all strict comparisons with larger point
in \(B\), and all bits of the new reals. There are countably
many comparisons, because \(B\) is countable and the order
is locally countable. Given a function \(l\in\omega^\omega\),
perform the following construction. At step \(n\), choose the
trial real of Lemma~\ref{dom:lemma:trial} for the first \(n+1\)
tests and the current diagram. Retain its first \(l(n)\)
bits as prescriptions on the new reals. Next insert the
scheduled comparison using a fresh column, and settle the
scheduled new bit. Choose the new column index larger than
all prescribed bit positions and all previously used column
indices. The tracing argument then preserves every existing
prescription. Each stage remains consistent with the actual
old values.

Fix all choices so that a finite history
\(s\in\omega^{<\omega}\) determines the current diagram and
the next trial. For each instance \(I\) of a test, define
\(H_I(s)\) to be a sufficient prefix length provided by
Lemma~\ref{dom:lemma:trial} at that stage. Put \(H_I(s)=0\)
when the test is not yet active. No effectiveness condition
is imposed on these functions. There are at most
\[
 \max\{\aleph_0,|A|\}<\mathfrak d
\]
many instances. By Lemma~\ref{dom:lemma:lengths}, choose
\(l\) exceeding each \(H_I\) along its own histories
infinitely often. Every instance therefore receives a
sufficient prefix at a stage when it is active.

The finite conditions give nested nonempty compact sets of
assignments on \(B\), with the old reals fixed. Choose their
common solution; all its bits have in fact been settled.
Every positive decision remains true for the final
assignment. Every negative decision is witnessed by a
finite diagram consisting of an old true diagram, the
current new equations, and the retained bit prescriptions.
This is a true diagram in the enlarged family and continues
to exclude the test. The diagram decision property
therefore holds on \(A\cup B\).

\begin{proof}[Proof of Theorem~\ref{dom:theorem}]
Well-order \(P\) in its initial ordinal. At each step add
the unassigned part of the principal down-set of the next
point, using the extension just proved; skip a step if that
part is empty. Before a step \(\alpha<|P|\leq\mathfrak d\),
the old domain is a union of \(|\alpha|\) countable sets and
therefore has size at most
\(\max\{\aleph_0,|\alpha|\}<\mathfrak d\). This remains
valid when \(\mathfrak d\) is singular. At limit stages
the diagram decision property persists by finite support.
We obtain the required family and a recorded column
equation for every strict comparison. Each such equation
gives the one-one reduction \(k\mapsto c_i(k)\), which is
computable and injective. For the reflexive comparisons use
the identity map.

To prove \eqref{dom:eq:avoidance}, suppose
\(\Phi_e^{\bigoplus_{q\in F}Y_q}=Y_p\), where
\(p\nleq q\) for every \(q\in F\). The set of tuples on
which some convergent output disagrees with the
corresponding bit of the first real is computably open.
The actual tuple is outside it. The decision property
therefore gives a true finite diagram excluding this
disagreement test.

Choose a free position \(f(k)\) of \(p\) larger than every
bit position prescribed in that diagram. Flip this bit
and propagate the change through its column equations
using the solution operator. All prescribed bits stay
fixed. Every equation points downward in \(P\); since
\(p\nleq q\), no bit at any \(q\in F\) can trace to the
changed bit of \(p\). Thus the finite oracle join is
unchanged while the bit of \(Y_p\) at \(f(k)\) changes.
The same total computation now produces a finite
disagreement in a solution of the diagram, contradicting
exclusion. This proves \eqref{dom:eq:avoidance}.
\end{proof}

\begin{corollary}
\label{dom:corollary}
If \(\mathfrak d=\mathfrak c\), then every locally countable
partial order of size at most the continuum embeds into
the Turing degrees.
\end{corollary}

For comparison, in the countable-support Sacks product over
a model of CH used in the main theorem,
\(\mathfrak d=\aleph_1\). The finite-range reading argument
gives a ground-model pointwise bound for every new member
of \(\omega^\omega\): at coordinate \(n\), take the maximum
of the finitely many possible values. A ground-model
dominating family of size \(\aleph_1\) therefore remains
dominating. The counterexample in that extension has
cardinality \(\aleph_2=\mathfrak d^+\).

\section*{AI Disclosure Statement}
GPT-6.3 Astra was used in developing the independence proof and the
accompanying Lean formalization. GPT-6 Astra Pro was also used to organize,
draft, revise, and check the exposition and its correspondence with the
Lean formalization. The author is responsible for the mathematical content,
the references, and the decision to publish the paper and the code.
The precise scope of the formal development and its reproducibility
procedures are described in \cref{sec:formalization}.

\end{document}